\documentclass[12pt]{article}
\usepackage{amsmath,amssymb,amsthm,times,authblk,mathtools,url,cite}
\usepackage[colorlinks=true, linkcolor=blue, urlcolor=black, citecolor = blue, anchorcolor = blue, linktocpage]{hyperref}
\usepackage{color}
\usepackage{orcidlink}
\usepackage[normalem]{ulem}
\usepackage{caption}

\newcommand{\comment}[1]{}

\newtheorem{theorem}{Theorem}

\theoremstyle{remark}
\newtheorem{remark}{Remark}

\allowdisplaybreaks 

\title{Interlacing of zeros of quasi-orthogonal $q$-Meixner polynomials of order $2$}
\author{Pinaki Prasad Kar$^{a}$\ \orcidlink{0000-0001-6801-9603}, Kerstin Jordaan$^{b,c}$\ \orcidlink{0000-0002-1675-5366}}
\affil{
$^{a}$Department of Mathematics, Siksha `O' Anusandhan University, Bhubaneswar, 751030, Odisha, India
\newline \textit{E-mail}: \textup{pinakipk@gmail.com, pinakiprasadkar@soa.ac.in}\\
$^{b}$College of Economic and Management Sciences, University of South Africa, Pretoria, 0003, South Africa \\
$^{c}$DSTI-NRF Centre of Excellence in Mathematical and Statistical Sciences (CoE-MaSS), South Africa
\newline \textit{E-mail}: \textup{jordakh@unisa.ac.za}
}

\begin{document}
\maketitle

\begin{abstract}

\noindent We study interlacing properties of zeros of quasi-orthogonal (order $2$) $q$-Meixner polynomials $\widetilde{M}_n\left(z; b/q^2, cq^2; q\right)$
 on a $q$-lattice with respect to a positive discrete weight.
 Explicit parameter conditions are established under which all $n$ zeros are real and distinct
 and interlace with the zeros of the orthogonal polynomial $\widetilde{M}_{n-1}(z;b,c;q)$.
 Under these conditions, we determine the location of the smallest zero relative to $z=1$ and
 derive ordering bounds for the first three zeros in terms of the shifted parameters and $q$-lattice points.
 We also investigate interlacing with the orthogonal polynomial $\widetilde{M}_{n}(z;b,c;q)$ and
 show that consecutive degree quasi-orthogonal polynomials of order $2$ interlace when completed by the linear factors $(z-b)$ and $(z-b/q)$.
Numerical examples are presented to illustrate the main results and the different interlacing patterns.
\end{abstract}

\noindent {\it{MSC:}} 33D15; 33D45

\vspace{.2in} \noindent {\it {Keywords:}} Interlacing of zeros, Quasi-orthogonal polynomials, $q$-Meixner polynomials.

\section{Introduction}\label{Section-1}
The sequence of monic $q$-Meixner polynomials $\left\{\widetilde{M}_n\left(q^{-x};b,c;q\right)\right\}_{n=0}^{\infty}$ defined by (cf. \cite[(14.13.4)]{Koekoek-Book})
\begin{equation}\label{s1e1}
  \widetilde{M}_{n}\left(q^{-x};b,c;q\right) := \frac{(-1)^n (b q;q)_n c^n}{q^{n^2}}\ _2\phi_1\left(\begin{matrix} q^{-n}, q^{-x} \\ bq \end{matrix};q,-\frac{q^{n+1}}{c}\right),
\end{equation}
is orthogonal with respect to the discrete weight
\begin{equation*}
  w^q(x;b,c) = \frac{(bq;q)_x c^x q^{\binom{x}{2}}}{(q,-bcq;q)_x}
\end{equation*}
when $0<q<1$, $0\leq bq<1$, $c>0$, and $x\in\mathbb{N}_0 = \{0,1,2,\ldots\}$.

Using the transformation $z = q^{-x}$ (or equivalently $x = \frac{\ln z}{-\ln q}$), as $x$ strictly increases over $(0,\infty)$, the variable $z$ strictly increases over $(1,\infty)$. Consequently, \eqref{s1e1} can be expressed in terms of $z$ as
\begin{equation}\label{s1e2}
  \widetilde{M}_{n}\left(z;b,c;q\right) := \frac{(-1)^n (b q;q)_n c^n}{q^{n^2}}\ _2\phi_1\left(\begin{matrix} q^{-n}, z \\ bq \end{matrix};q,-\frac{q^{n+1}}{c}\right),\ z\in \mathbb{C}.
\end{equation}
Since $\left\{\widetilde{M}_n\left(z;b,c;q\right)\right\}_{n=0}^{\infty}$ forms an orthogonal polynomial sequence,
the zeros of $\widetilde{M}_{n}\left(z;b,c;q\right)$ and $\widetilde{M}_{n-1}\left(z;b,c;q\right)$ interlace.
Moreover, there is at most one zero of $\widetilde{M}_{n}\left(z;b,c;q\right)$ in each interval $\left(q^{-k}, q^{-k-1}\right)$ for $k=0,1,\ldots$,
where the measure is supported on the set of $q$-lattice points $\{q^{-x}:x=0,1,2,\ldots\}$.

The sequence of monic $q$-Meixner polynomials satisfies the three-term recurrence relation (see \cite[(14.13.3)]{Koekoek-Book})
\begin{equation}\label{s1e3}
  \widetilde{M}_{n}\left(z;b,c;q\right) = \left(z-A_n^q(b,c)\right) \widetilde{M}_{n-1}\left(z;b,c;q\right)
   + B_n^{q}(b,c) \widetilde{M}_{n-2}\left(z;b,c;q\right),
\end{equation}
where $A_n^q(b,c)=\frac{c \left(1-b q^n\right)+q \left(1-q^{n-1}\right) \left(c+q^{n-1}\right)+q^{2 n-1}}{q^{2 n-1}}$ and
$B_n^{q}(b,c) = \frac{c(q^{n-1}-1)(1-bq^{n-1})(c+q^{n-1})}{q^{4n-5}}.$

At parameter values where the hypergeometric representation is singular, the monic polynomials are understood by polynomial continuation, equivalently through the recurrence relation \eqref{s1e3}.
Throughout this paper, we assume $0<q<1$.

Extending the parameters of an orthogonal family past their standard orthogonality bounds frequently leads to quasi-orthogonal polynomials, first formulated by Riesz \cite{Riesz}.
Given a positive discrete weight $w(z)$ on a countable support $\{z_i\}_{i=0}^{\infty}$ and an integer $1 \le k < n$,
a degree $n$ polynomial $Q_n(z)$ is quasi-orthogonal of exact order $k$ if it is orthogonal to all polynomials of degree at most $n - k - 1$, that is,
\begin{equation*}
  \sum_{i=0}^{\infty} z_i^j Q_n(z_i) w(z_i) = 0 \quad (j = 0, 1, \dots, n - k - 1)
\end{equation*}
while $\sum\limits_{i=0}^{\infty} z_i^{n-k} Q_n(z_i) w(z_i) \neq 0.$
In the fully orthogonal case, every zero is real, simple, and situated inside the convex hull of the support, with strict interlacing holding between consecutive degrees.
Under quasi-orthogonality of order $k$, up to $k$ zeros can migrate outside the support (and, for $k \ge 2$, may even form complex conjugate pairs; see, for example, \cite{Brezinski2004, Brezinski2019}),
while conventional interlacing properties may no longer hold without additional conditions or auxiliary points.

The zero distribution of quasi-orthogonal Meixner polynomials has been studied in both the classical and the $q$-settings.
In the classical Meixner case, Driver and Jooste \cite{Driver2017} investigated interlacing of the zeros of quasi-orthogonal order $1$ Meixner polynomials,
while Jooste and Jordaan \cite{Jooste2023} investigated quasi-orthogonal polynomials of order $2$.
Among other results, they established conditions under which the zeros are real, distinct and positive,
obtained bounds for the first few zeros, and derived interlacing relations with the corresponding orthogonal Meixner polynomials.
They also showed how interlacing between polynomials of consecutive degrees can be obtained by introducing suitable linear factors.
These results provide a classical counterpart to the questions on the location and interlacing of zeros considered here.

Parameter shifts and finite connection relations provide a systematic approach to quasi-orthogonality and the location of zeros,
as developed by Brezinski, Driver and Redivo-Zaglia \cite{Brezinski2004, Brezinski2019} and by Tcheutia, Jooste and Koepf \cite{Tcheutia2018}.
Mixed recurrence relations have also been used to investigate interlacing between related $q$-orthogonal families \cite{Tcheutia2018-1}.
In the quasi-orthogonal setting, corresponding investigations for $q$-Laguerre \cite{Kar2021} and little $q$-Jacobi polynomials \cite{Kar2022-1}
establish zero bounds and interlacing relations with orthogonal counterparts.

For the $q$-Meixner family, our recent work~\cite{Jordaan2026} established quasi-orthogonality
for arbitrary admissible order $k$ through simultaneous shifts of the parameters $b$ and $c$.
In the order $1$ case, we further investigated the zeros and their interlacing properties.
In particular, the zero distribution in this case is more restrictive than in higher orders:
there is only one exceptional zero, while all the zeros remain real.
We also obtained interlacing relations involving the corresponding orthogonal $q$-Meixner polynomials and polynomials of different degrees.

The present paper continues this investigation by focusing on quasi-orthogonal $q$-Meixner polynomials of order $2$.
In this case, two zeros may lie outside the orthogonality region and may form a complex conjugate pair.
Thus, additional parameter restrictions are needed to guarantee that all zeros are real and distinct.
Even when all zeros are real, the interlacing patterns are more involved:
interlacing with the corresponding orthogonal polynomials or between consecutive degrees need not hold directly.
We therefore investigate the location of the zeros relative to $z=1$, the parameters $b$ and $b/q$, and the $q$-lattice points.
We also establish interlacing results in which suitable linear factors provide the additional points needed to recover interlacing.

In \cite[Theorem 1]{Jordaan2026}, the general quasi-orthogonality of $q$-Meixner polynomials of order $k$ is established.
Setting $k=2$, we obtain the quasi-orthogonal $q$-Meixner polynomials of order $2$.
For the convenience of the reader, we restate this result below:
\begin{theorem}\label{q-o2}
Suppose that $c>0$, $n\geq 3$, and $q<b<q^{-1}$.
Then $\widetilde{M}_n\left(z;b/q^2, cq^2; q\right)$ is quasi-orthogonal of order $2$
with respect to the discrete weight $w^q(x;b,c) = \displaystyle\frac{(bq;q)_x c^x q^{\binom{x}{2}}}{(q,-bcq;q)_x}$ supported at $z=q^{-x}$ ($x=0,1,2,\dots$),
and at least $n-2$ of its zeros lie in $(1,\infty)$.
\end{theorem}
By Theorem \ref{q-o2}, at most two zeros lie outside the interval $(1, \infty)$,
and when two zeros lie outside this interval they may potentially be complex (see \cite{Brezinski2019}).
For example, when $n=7$, $q=0.35$, $0.35 < b = 1.05 < 0.35^{-1}$, and $c=5$,
there are exactly five zeros of $\widetilde{M}_7\left(z;b/q^2, cq^2; q\right)$ in $(1,\infty)$, namely
\begin{equation*}
  85.46509,\quad 872.59166,\quad 7778.76705,\quad 69438.08678,\quad 714479.12239,
\end{equation*}
while the remaining two zeros form the complex conjugate pair $1.63064 \pm 0.94203 i$.

In Section \ref{Sec2}, we identify parameter conditions ensuring that all $n$ zeros are real and distinct.
We also locate the first few zeros with respect to $z=1$, the shifted parameters, and the $q$-lattice points,
and obtain interlacing results, including cases where extra linear factors are needed to restore interlacing.
Finally, we present numerical examples illustrating the main results and the different interlacing patterns in Section \ref{Sec3}.

\section{Zeros of quasi-orthogonal $q$-Meixner polynomials of order $2$}\label{Sec2}
We begin this section by establishing conditions under which all zeros of
the order 2 quasi-orthogonal polynomial $\widetilde{M}_n\left(z; b/q^2, cq^2; q\right)$ are real, distinct,
and interlace with the zeros of the orthogonal polynomial $\widetilde{M}_{n-1}\left(z; b, c; q\right)$.
\begin{theorem}\label{s2t3}
 If $n\ge 3,$ $n\in\mathbb{N},$ $q<b<\displaystyle{\frac{1+cq}{c+q^{n-1}}}$ such that $0<bq<1,$ and  $c>0$,
 then the zeros of the quasi-orthogonal order $2$ polynomial $\widetilde{M}_n\left(z;\displaystyle{b/q^2}, cq^2; q\right)$
and the orthogonal polynomial $\widetilde{M}_{n-1}\left(z; b, c; q\right),$
both with respect to the weight $w^q(x;b,c)$, interlace.
\end{theorem}

\begin{proof}
  Replacing $b$ by $\displaystyle{b/q}$ and $c$ by $cq$ in \cite[(4)]{Jordaan2026},
  and substituting the expressions for $\widetilde{M}_n\left(z;\displaystyle{b/q}, cq; q\right)$ and
  $\widetilde{M}_{n-1}\left(z;\displaystyle{b/q}, cq; q\right)$ from \cite[(4)]{Jordaan2026}
  into the resulting equation, we obtain
  \begin{equation}\label{s2t3e1}
    \widetilde{M}_n\left(z;b/q^2, c q^2 ; q\right) = \widetilde{M}_n\left(z;b, c;q\right)
     + C_n^{q}(b,c) \widetilde{M}_{n-1}\left(z;b, c;q\right) + D_n^{q}(b,c) \widetilde{M}_{n-2}\left(z;b, c;q\right),
  \end{equation}
  where $C_n^{q}(b,c) = \displaystyle{\frac{c(1+q)(1-q^n)}{q^{2n-1}}}$ and $D_n^{q}(b,c) = \displaystyle{\frac{c^2 (1-q^{n-1}) (1-q^n)}{q^{4n-5}}}.$
  Moreover,
  \begin{equation*}
    B_n^q(b,c)+D_n^q(b,c)=\frac{c q^{n-1}(q^{n-1}-1)[1+cq-b(c+q^{n-1})]}{q^{4n-5}}<0,
  \end{equation*}
  since $0<q<1$ and $b<(1+cq)/(c+q^{n-1})$, where $B_n^{q}(b,c)$ is the coefficient of $\widetilde{M}_{n-2}\left(z;b, c;q\right)$ in \eqref{s1e3}.
  Hence,  $D_n^{q}(b,c) < - B_n^{q}(b,c)$ and the result follows from \cite[Theorem 10]{Joulak2005}.
\end{proof}
From Theorem \ref{s2t3}, the zeros $z_{1,n}^{(2)}<z_{2,n}^{(2)}<\cdots<z_{n,n}^{(2)},$
of $\widetilde{M}_n(z;b/q^2,cq^2;q)$ are all real and distinct.
Moreover, these zeros interlace with the zeros of the orthogonal polynomial $\widetilde{M}_{n-1}(z;b,c;q)$.
Since the latter is orthogonal on $(1,\infty)$, all its zeros lie in $(1,\infty).$
Consequently, the zeros $z_{2,n}^{(2)}, z_{3,n}^{(2)}, \ldots, z_{n,n}^{(2)}$ are all $>1.$
Therefore, it is interesting to determine the location of the smallest zero $z_{1,n}^{(2)}.$
This can be done by evaluating $\widetilde{M}_n(z;b/q^2,cq^2;q)$ at $z=1.$
We summarise the result in the following theorem.
\begin{theorem}\label{s2t4}
  Assume the conditions of Theorem \ref{s2t3} hold.
  Then the smallest zero $z_{1,n}^{(2)},$ of the quasi-orthogonal order $2$ polynomial $\widetilde{M}_n(z;b/q^2,cq^2;q),$ with respect to the weight $w^q(x;b,c)$ satisfies
  \begin{equation*}
    z_{1,n}^{(2)}
    \begin{cases}
    <1; & b<1,\\
    =1; & b=1,\\
    >1; & b>1.
    \end{cases}
  \end{equation*}
\end{theorem}
\begin{proof}
From Theorem \ref{s2t3} and the orthogonality of $\widetilde{M}_{n-1}(z;b,c;q)$ on $(1,\infty),$
we have $z_{j,n}^{(2)}>1$ for $j=2,\dots,n$  and hence $1-z_{j,n}^{(2)}<0.$
As $\widetilde{M}_n(z;b/q^2,cq^2;q)$ is monic,
\begin{equation*}
\widetilde{M}_n(1;b/q^2,cq^2;q)=\prod_{j=1}^{n}\left(1-z_{j,n}^{(2)}\right)
=\left(1-z_{1,n}^{(2)}\right) \prod_{j=2}^{n}\left(1-z_{j,n}^{(2)}\right).
\end{equation*}
This implies,
\begin{equation}\label{s2t4e1}
\operatorname{sgn} \left(\widetilde{M}_n(1;b/q^2,cq^2;q)\right) = (-1)^{n-1}\operatorname{sgn}\left(1-z_{1,n}^{(2)}\right).
\end{equation}
On the other hand, evaluating $\widetilde{M}_n(z;b/q^2,cq^2;q)$ at $z=1$ gives
$$\widetilde{M}_n(1;b/q^2,cq^2;q)=\frac{(-1)^n c^n (bq;q)_{n-2}(b-q)(b-1)}{q^{(n-1)^2}}.$$
Since $c>0,$ $q<b,$ and $0<bq<1,$ the factors $c^n,$ $(bq;q)_{n-2}$ and $b-q$ are positive.
Thus,
\begin{equation}\label{s2t4e2}
\operatorname{sgn}\left(\widetilde{M}_n(1;b/q^2,cq^2;q)\right) = (-1)^n\operatorname{sgn}(b-1).
\end{equation}
Equating \eqref{s2t4e1} and \eqref{s2t4e2} yields
\begin{equation*}
\operatorname{sgn}\bigl(1-z_{1,n}^{(2)}\bigr) = -\operatorname{sgn}(b-1).
\end{equation*}
When $b=1,$ this gives $1-z_{1,n}^{(2)}=0;$ otherwise it determines the sign
of $1-z_{1,n}^{(2)}$ opposite to that of $b-1.$
Hence the location of $z_{1,n}^{(2)}$ is exactly as claimed.
\end{proof}

\begin{remark}
Considering \eqref{s2t3e1}, if $f_n(z)=\displaystyle{\frac{\widetilde{M}_{n}\left(z;b,c; q\right)}{\widetilde{M}_{n-1}\left(z;b,c; q\right)}},$
then
\begin{equation*}
   f_n(1) f_{n-1}(1) + C_n^{q}(b,c) f_{n-1}(1) + D_n^{q}(b,c) = - \frac{c^2 (1-b) (b-q)}{q^{2n-3}} < 0
  \end{equation*}
  for $c > 0$ and $q<b<1$
  gives the same conclusion $z_{1,n}^{(2)}<1$ by \cite[Theorem 9]{Joulak2005}.
  However, the direct evaluation at $z = 1$ provides the complete characterization for all three cases.
\end{remark}

We now derive bounds for the first three zeros of the quasi-orthogonal $q$-Meixner polynomial of order $2$, which are needed to establish the subsequent results.
\begin{theorem}\label{s4t3}
Let $n \ge 3$, $n \in \mathbb{N}$, $q < 1 < b < q^{-1}$, $c > 0$, and $b < \displaystyle\frac{1+cq}{c+q^{n-1}}$.
Then the first three zeros of the polynomial $\widetilde{M}_{n}\left(z; b/q^2, cq^2; q\right)$,
which is quasi-orthogonal of order $2$ with respect to the $q$-Meixner weight $w^q(x;b,c)$, satisfy
\begin{equation*}
1 < z_{1,n}^{(2)} < b < z_{2,n}^{(2)} < q^{-1} < b/q < q^{-2} < z_{3,n}^{(2)}.
\end{equation*}
\end{theorem}

\begin{proof}
Since $q < 1 < b < q^{-1}$, the parameter ordering yields $1 < b < q^{-1} < b/q < q^{-2}$. Let $x_{1,n-1} < x_{2,n-1} < \dots < x_{n-1,n-1}$ denote the zeros of the monic orthogonal $q$-Meixner polynomial $\widetilde{M}_{n-1}(z; b, c; q)$. By Theorem \ref{s2t3}, the zeros $z_{j,n}^{(2)}$ of $\widetilde{M}_{n}\left(z; b/q^2, cq^2; q\right)$ interlace with those of $\widetilde{M}_{n-1}(z; b, c; q)$ as follows:
\begin{equation}\label{s4t3e1}
z_{1,n}^{(2)} < x_{1,n-1} < z_{2,n}^{(2)} < x_{2,n-1} < z_{3,n}^{(2)} < \dots < x_{n-1,n-1} < z_{n,n}^{(2)}.
\end{equation}
For the orthogonal polynomial $\widetilde{M}_{n-1}(z; b, c; q)$, discrete orthogonality implies that there is at most one zero in each $q$-lattice interval.
Since $\operatorname{sgn}\left(\widetilde{M}_{n-1}(1; b, c; q)\right) \ne \operatorname{sgn}\left(\widetilde{M}_{n-1}(q^{-1}; b, c; q)\right)$,
the polynomial $\widetilde{M}_{n-1}(z; b, c; q)$ has exactly one zero in $(1, q^{-1})$.
Consequently, the first two zeros satisfy $1 < x_{1,n-1} < q^{-1} < x_{2,n-1}$.

Direct evaluation of the quasi-orthogonal polynomial $\widetilde{M}_{n}\left(z; b/q^2, cq^2; q\right)$ at the points $1,b,q^{-1},b/q,q^{-2}$ yields the sign relations:
\begin{multline*}
\operatorname{sgn}\left(\widetilde{M}_{n}\left(1;b/q^2,cq^2; q\right)\right) = - \operatorname{sgn}\left(\widetilde{M}_{n}\left(b;b/q^2,cq^2; q\right)\right)
= \operatorname{sgn}\left(\widetilde{M}_{n}\left(q^{-1};b/q^2,cq^2; q\right)\right)\\
= \operatorname{sgn}\left(\widetilde{M}_{n}\left(b/q;b/q^2,cq^2; q\right)\right) = \operatorname{sgn}\left(\widetilde{M}_{n}\left(q^{-2};b/q^2,cq^2; q\right)\right) = (-1)^n.
\end{multline*}
Since $\operatorname{sgn}\left(\widetilde{M}_{n}\left(1; b/q^2, cq^2; q\right)\right) \ne \operatorname{sgn}\left(\widetilde{M}_{n}\left(b; b/q^2, cq^2; q\right)\right),$
there is an odd number of zeros of $\widetilde{M}_{n}\left(z; b/q^2, cq^2; q\right)$ in $(1,b).$
Furthermore, since $x_{2,n-1} > q^{-1} > b$, the interlacing relation \eqref{s4t3e1} implies that $z_{3,n}^{(2)} > x_{2,n-1} > b$, restricting at most two zeros, namely $z_{1,n}^{(2)}$ and $z_{2,n}^{(2)},$ to the interval $(1, b)$. Therefore, $(1, b)$ contains exactly one zero. By Theorem \ref{s2t4}, $b > 1$ implies $z_{1,n}^{(2)} > 1$, which establishes $1 < z_{1,n}^{(2)} < b$.

Next, because $\operatorname{sgn}\left(\widetilde{M}_{n}\left(b; b/q^2, cq^2; q\right)\right) \ne \operatorname{sgn}\left(\widetilde{M}_{n}\left(q^{-1}; b/q^2, cq^2; q\right)\right)$, there is an odd number of zeros in $(b, q^{-1})$. Since $z_{1,n}^{(2)} < b$ and $z_{3,n}^{(2)} > q^{-1}$, the zero $z_{2,n}^{(2)}$ is the sole candidate in this interval, yielding $b < z_{2,n}^{(2)} < q^{-1}$.

Finally,
\begin{equation*}
\operatorname{sgn}\left(\widetilde{M}_{n}\left(q^{-1}; b/q^2, cq^2; q\right)\right) = \operatorname{sgn}\left(\widetilde{M}_{n}\left(b/q; b/q^2, cq^2; q\right)\right) = \operatorname{sgn}\left(\widetilde{M}_{n}\left(q^{-2}; b/q^2, cq^2; q\right)\right),
\end{equation*}
so there is an even number of zeros of $\widetilde{M}_{n}\left(z; b/q^2, cq^2; q\right)$ in each of $(q^{-1},b/q)$ and $(b/q,q^{-2}).$
For $n\geq 4$, separation by lattice points gives $x_{3,n-1}>q^{-2}$.
By \eqref{s4t3e1}, $z^{(2)}_{4,n}>x_{3,n-1}>q^{-2}$.
Thus at most $z^{(2)}_{3,n}$ can lie in $(q^{-1},q^{-2})$. For $n=3$, there is no fourth zero.
Since $z_{3,n}^{(2)}$ is the only possible zero in $(q^{-1},q^{-2}),$ but there must be an even number of zeros in the interval,
no zeros lie in this interval, forcing $z_{3,n}^{(2)}>q^{-2}.$
\end{proof}
Next, we investigate how the zeros of the
order $2$ quasi-orthogonal polynomial $\widetilde{M}_n(z; b/q^2, cq^2; q)$
interlace with those of the orthogonal polynomial $\widetilde{M}_n(z; b, c; q)$,
along with the precise location of the smallest zero of the orthogonal polynomial.
\begin{theorem}\label{s4t4}
Assume that $n\ge 3$, $n\in\mathbb{N},$ $1<b<q^{-1}$, $b<\displaystyle\frac{1+cq}{c+q^{n-1}}$ and $c>0$.
Let $\left\{z_{i,n}^{(2)}\right\}_{i=1}^{n}$ and $\left\{x_{i,n}\right\}_{i=1}^{n}$
denote, respectively, the zeros of the quasi-orthogonal order $2$ polynomial $\widetilde{M}_{n}\left(z; b/q^2, cq^2; q\right)$
and the orthogonal polynomial $\widetilde{M}_{n}\left(z; b, c; q\right),$
both with respect to the $q$-Meixner weight $w^q(x;b,c)$.
\begin{enumerate}
  \item[(i)] If $1 < b \le \displaystyle\frac{1+cq+q^n}{c+q^{n-1}+q^n},$
           then the zeros of $\widetilde{M}_{n}\left(z; b/q^2, cq^2; q\right)$
           and $\widetilde{M}_{n}\left(z; b, c; q\right)$ interlace as
           \begin{equation}\label{s4t4e1}
             1 < z_{1,n}^{(2)} < x_{1,n} < z_{2,n}^{(2)} < q^{-1} < x_{2,n} < z_{3,n}^{(2)} < \cdots < z_{n,n}^{(2)} < x_{n,n}.
           \end{equation}
  \item[(ii)] If $\displaystyle\frac{1+cq+q^n}{c+q^{n-1}+q^n} < b < \frac{1+cq+q^{n-1}}{c+q^{n-1}+q^n},$
           then the $n-2$ zeros of $\widetilde{M}_{n}\left(z; b/q^2, cq^2; q\right)$
           and the $n-1$ zeros of $\widetilde{M}_{n}\left(z; b, c; q\right)$ interlace on $(q^{-1},\infty)$ as in \eqref{s4t4e1}.
           In addition, the position of the smallest zero $x_{1,n}$ of $\widetilde{M}_{n}\left(z; b, c; q\right)$ is given by
           \begin{equation*}
            \begin{cases}
              1 < z_{1,n}^{(2)} < x_{1,n} < z_{2,n}^{(2)} < q^{-1}, & \text{if } E_n^q(b,c) < x_{1,n}; \\
              1 < z_{1,n}^{(2)} = x_{1,n} < z_{2,n}^{(2)} < q^{-1}, & \text{if } E_n^q(b,c) = x_{1,n}; \\
              1 < x_{1,n} < z_{1,n}^{(2)} < z_{2,n}^{(2)} < q^{-1}, & \text{if } E_n^q(b,c) > x_{1,n},
            \end{cases}
           \end{equation*}
           where $E_n^q(b,c) = \displaystyle\frac{bq^n - \left[(1-bq^{n-1})+c(q-b)\right]}{q^n}$.
\end{enumerate}
\end{theorem}

\begin{proof}
Evaluating the $q$-contiguous relation
\begin{multline}\label{s4t4e2}
  \frac{(c+q^{n-1})(1-bq^{n-1})}{c(1-q^n)} \widetilde{M}_{n}\left(z; b/q^2, cq^2; q\right)
  = \frac{q^{n-1}\left[(1-bq^{n-1})+c(q-b)\right]}{c(1-q^n)} \widetilde{M}_{n}\left(z; b, c; q\right) \\
  +\left(z-E_n^q(b,c)\right) \widetilde{M}_{n-1}\left(z; b, c; q\right),
\end{multline}
at the consecutive zeros $x_{i,n}$ and $x_{i+1,n},$ $i\in\{1,\ldots,n-1\},$
of $\widetilde{M}_{n}\left(z; b, c; q\right),$ we obtain
\begin{multline}\label{s4t4e3}
  \frac{(c+q^{n-1})^2 (1-bq^{n-1})^2}{c^2(1-q^n)^2} \widetilde{M}_{n}\left(x_{i,n}; b/q^2, cq^2; q\right) \widetilde{M}_{n}\left(x_{i+1,n}; b/q^2, cq^2; q\right) \\
  = \left(x_{i,n}-E_n^q(b,c)\right) \left(x_{i+1,n}-E_n^q(b,c)\right) \widetilde{M}_{n-1}\left(x_{i,n}; b, c; q\right) \widetilde{M}_{n-1}\left(x_{i+1,n}; b, c; q\right).
\end{multline}
\begin{enumerate}
\item[(i)] Note that $1<\displaystyle\frac{1+cq+q^n}{c+q^{n-1}+q^n}$ if and only if $c<\displaystyle\frac{1-q^{n-1}}{1-q},$
which implies that $1<b\le \displaystyle\frac{1+cq+q^n}{c+q^{n-1}+q^n} < \frac{1+cq}{c+q^{n-1}}.$
By Theorem \ref{s2t3}, the zeros of $\widetilde{M}_{n}\left(z; b/q^2, cq^2; q\right)$
are real, distinct, and interlace with those of $\widetilde{M}_{n-1}\left(z; b, c; q\right)$ as in \eqref{s4t3e1}.
Furthermore, $b\le \displaystyle\frac{1+cq+q^n}{c+q^{n-1}+q^n}$ if and only if $E_n^q(b,c)\le 1.$
Since $\widetilde {M}_n(z;b,c;q)$ is orthogonal with respect to the $q$-Meixner measure supported on the $q$-lattice $\{q^{-k}:k\in\mathbb{N}_0\}$,
its zeros are real, simple, and lie in $(1,\infty)$.
Therefore, the product $\left(x_{i,n}-E_n^q(b,c)\right) \left(x_{i+1,n}-E_n^q(b,c)\right) > 0$ for every $i\in\{1,\ldots,n-1\}.$
In addition, the interlacing of zeros between the polynomials of consecutive degrees
$\widetilde{M}_{n}\left(z; b, c; q\right)$ and $\widetilde{M}_{n-1}\left(z; b, c; q\right)$ implies that
$\widetilde{M}_{n-1}\left(x_{i,n}; b, c; q\right) \widetilde{M}_{n-1}\left(x_{i+1,n}; b, c; q\right)<0$ for every $i\in\{1,\ldots,n-1\}.$
Thus, we conclude from \eqref{s4t4e3} that the $n$ zeros of the quasi-orthogonal order $2$ polynomial
$\widetilde{M}_{n}\left(z; b/q^2, cq^2; q\right)$ interlace with those of the orthogonal polynomial $\widetilde{M}_{n}\left(z; b, c; q\right).$
Because $\operatorname{sgn}\left(\widetilde{M}_{n}(1; b, c; q)\right) \ne \operatorname{sgn}\left(\widetilde{M}_{n}(q^{-1}; b, c; q)\right)$
for the given conditions, the polynomial $\widetilde{M}_{n}(z; b, c; q)$ has exactly one zero in $(1, q^{-1})$ and at most one zero in $(q^{-1}, q^{-2})$.
Consequently, $1 < x_{1,n} < q^{-1} < x_{2,n}.$
Also, by Theorem \ref{s4t3}, both $z_{1,n}^{(2)}$ and $z_{2,n}^{(2)}$ lie in $(1, q^{-1})$.
Thus, we have $1 < z_{1,n}^{(2)} < x_{1,n} < z_{2,n}^{(2)} < q^{-1} < x_{2,n}$.
The remaining $n-2$ zeros lie in the intervals $(x_{2,n},x_{3,n}), \ldots, (x_{n-1,n},x_{n,n}).$
Since the polynomial has degree $n$, each of these intervals contains exactly one zero, and there are no additional zeros.
This establishes the interlacing relation in \eqref{s4t4e1}.

\item[(ii)] Since $1<b<\displaystyle\frac{1+cq}{c+q^{n-1}}$ and $c>0$ by assumption, Theorem \ref{s2t3} implies that
the zeros of $\widetilde{M}_{n}\left(z; b/q^2, cq^2; q\right)$ are real, distinct,
and interlace with those of $\widetilde{M}_{n-1}\left(z; b, c; q\right)$ as in \eqref{s4t3e1}.
Note that $1<\displaystyle\frac{1+cq+q^{n-1}}{c+q^{n-1}+q^n}$ if and only if $c<\displaystyle\frac{1-q^n}{1-q}$,
and the condition $\displaystyle\frac{1+cq+q^n}{c+q^{n-1}+q^n} < b < \frac{1+cq+q^{n-1}}{c+q^{n-1}+q^n}$ is equivalent to $1<E_n^q(b,c)<q^{-1}$.
For the orthogonal polynomial $\widetilde{M}_{n}\left(z; b, c; q\right)$, we have $1<x_{1,n}<q^{-1}<x_{2,n}$.
Since $E_n^q(b,c) < q^{-1} < x_{2,n} < \cdots < x_{n,n}$,
we have $\left(x_{i,n}-E_n^q(b,c)\right)\left(x_{i+1,n}-E_n^q(b,c)\right) > 0$ for every $i \in \{2, \ldots, n-1\}$,
so \eqref{s4t4e3} shows that $\widetilde{M}_{n}\left(z; b/q^2, cq^2; q\right)$
has at least one zero in each interval $(x_{i,n}, x_{i+1,n})$ for $i \in \{2, \ldots, n-1\}$.
By Theorem \ref{s4t3}, $1 < z_{1,n}^{(2)} < z_{2,n}^{(2)} < q^{-1}$ and also $q^{-1} < x_{2,n}$, hence we have
\begin{equation*}
  q^{-1} < x_{2,n} < z_{3,n}^{(2)} < x_{3,n} < z_{4,n}^{(2)} < \cdots < z_{n,n}^{(2)} < x_{n,n}.
\end{equation*}
For $i=1$, \eqref{s4t4e3} becomes
\begin{multline}\label{s4t4e4}
  \frac{(c+q^{n-1})^2 (1-bq^{n-1})^2}{c^2(1-q^n)^2} \widetilde{M}_{n}\left(x_{1,n}; b/q^2, cq^2; q\right) \widetilde{M}_{n}\left(x_{2,n}; b/q^2, cq^2; q\right) \\
  = \left(x_{1,n}-E_n^q(b,c)\right) \left(x_{2,n}-E_n^q(b,c)\right) \widetilde{M}_{n-1}\left(x_{1,n}; b, c; q\right) \widetilde{M}_{n-1}\left(x_{2,n}; b, c; q\right).
\end{multline}
Since $E_n^q(b,c)<q^{-1}<x_{2,n}$, we have $x_{2,n}-E_n^q(b,c)>0$,
while the interlacing of zeros of $\widetilde{M}_{n}\left(z; b, c; q\right)$ and $\widetilde{M}_{n-1}\left(z; b, c; q\right)$ yields
$\widetilde{M}_{n-1}\left(x_{1,n}; b, c; q\right) \widetilde{M}_{n-1}\left(x_{2,n}; b, c; q\right)<0$.
Moreover,
\begin{equation*}
  x_{1,n} < x_{1,n-1} < z_{2,n}^{(2)} < q^{-1} < x_{2,n} < z_{3,n}^{(2)}.
\end{equation*}
Thus $z_{2,n}^{(2)}$ always lies between $x_{1,n}$ and $x_{2,n}$, while $z_{3,n}^{(2)}, \ldots, z_{n,n}^{(2)}$ lie to the right of $x_{2,n}$.
Therefore, it follows from \eqref{s4t4e4} that
$\widetilde{M}_{n}\left(x_{1,n}; b/q^2, cq^2; q\right)$ and $\widetilde{M}_{n}\left(x_{2,n}; b/q^2, cq^2; q\right)$
have opposite signs when $E_n^q(b,c)<x_{1,n}$ (so $z_{1,n}^{(2)}<x_{1,n}$),
vanish at $x_{1,n}$ when $E_n^q(b,c)=x_{1,n}$ (so $z_{1,n}^{(2)}=x_{1,n}$),
and have the same sign when $E_n^q(b,c)>x_{1,n}$ (so $x_{1,n}<z_{1,n}^{(2)}$).
\end{enumerate}
\end{proof}

We conclude this section with an interlacing result for consecutive degrees of quasi-orthogonal $q$-Meixner polynomials of order $2$.
We prove that the $(n-1)$ zeros of $\widetilde{M}_{n-1}\left(z; b/q^2, cq^2; q\right)$
do not interlace directly with the $n$ zeros of $\widetilde{M}_{n}\left(z; b/q^2, cq^2; q\right)$
unless the linear factors $(z-b/q)$ and $(z-b)$ are included.

\begin{theorem}\label{s4t5}
Suppose that $n\ge 3$, $n\in\mathbb{N}$, $1<b<q^{-1}$, $c>0$, and $ b<\displaystyle\frac{1+cq}{c+q^{n-2}}$.
Then the zeros of $(z-b)\widetilde{M}_{n}\left(z;b/q^2,cq^2;q\right)$ and $(z-b/q)\widetilde{M}_{n-1}\left(z;b/q^2,cq^2;q\right)$
interlace as follows:
\begin{multline*}
1 < z_{1,n}^{(2)} < z_{1,n-1}^{(2)} < b < z_{2,n-1}^{(2)} < z_{2,n}^{(2)} < b/q < z_{3,n}^{(2)} < z_{3,n-1}^{(2)}\\
< z_{4,n}^{(2)} < \cdots < z_{n-1,n}^{(2)} < z_{n-1,n-1}^{(2)} < z_{n,n}^{(2)},
\end{multline*}
where both polynomials $\widetilde{M}_{n}\left(z;b/q^2,cq^2;q\right)$ and $\widetilde{M}_{n-1}\left(z;b/q^2,cq^2;q\right)$
are quasi-orthogonal of order $2$ with respect to the $q$-Meixner weight $w^q(x;b,c)$,
when $n\geq 4$; the case $n=3$ includes the quadratic boundary case.
\end{theorem}

\begin{proof}
Since $0<q<1$ and $c>0$, the assumption $b<\displaystyle\frac{1+cq}{c+q^{n-2}}<\frac{1+cq}{c+q^{n-1}}$ holds.
We first observe that
\begin{equation}\label{s4t5e0}
1<z_{1,n-1}^{(2)}<b<z_{2,n-1}^{(2)}<q^{-1}.
\end{equation}
For $n\ge4$, this follows directly from Theorem~\ref{s4t3} with $n$ replaced by $n-1$.
For $n=3$, the quadratic evaluations in Remark \ref{rem2}(ii) give
\begin{equation*}
\widetilde M_2(1;b/q^2,cq^2;q)>0,\qquad \widetilde M_2(b;b/q^2,cq^2;q)<0,\qquad \widetilde M_2(q^{-1};b/q^2,cq^2;q)>0.
\end{equation*}
Hence the quadratic has one zero in $(1,b)$ and one zero in $(b,q^{-1})$. These are its two zeros and are simple, establishing \eqref{s4t5e0}.
Evaluating the $q$-contiguous relation
  \begin{multline*}
  \left(z-\frac{b q^{2 n-3}+c \left(1-q^n\right)-\left(1-b q^{n-1}\right) \left(c+q^{n-1}\right)}{q^{2 n-2}}\right) \widetilde{M}_n\left(z;b/q^2, c q^2 ; q\right) \\
  = - \frac{\left(1-b q^{n-2}\right) \left(c +q^{n-2}\right) \left(1-b q^{n-1} + c q - b c\right)}{q^{3 n-4}} \widetilde{M}_{n-1}\left(z;b/q^2, c q^2 ; q\right) \\
   + (z-b) \left(z-b/q\right) \widetilde{M}_{n-1}\left(z;b, c; q\right)
\end{multline*}
at the consecutive zeros $z_{i,n}^{(2)}$ and $z_{i+1,n}^{(2)}$, $i\in\{1,\ldots,n-1\}$,
of $\widetilde{M}_n\left(z;b/q^2, c q^2 ; q\right)$, yields
  \begin{multline}\label{s4t5e1}
  \frac{\left(1-b q^{n-2}\right)^2 \left(c +q^{n-2}\right)^2 \left(1-b q^{n-1} + c q - b c\right)^2}{q^{6 n - 8}}
  \widetilde{M}_{n-1}\left(z_{i,n}^{(2)};b/q^2, c q^2 ; q\right) \widetilde{M}_{n-1}\left(z_{i+1,n}^{(2)};b/q^2, c q^2 ; q\right) \\
   =  \left(z_{i,n}^{(2)}-b\right) \left(z_{i+1,n}^{(2)}-b\right) \left(z_{i,n}^{(2)}-b/q\right) \left(z_{i+1,n}^{(2)}-b/q\right)
      \widetilde{M}_{n-1}\left(z_{i,n}^{(2)};b, c; q\right) \widetilde{M}_{n-1}\left(z_{i+1,n}^{(2)};b, c; q\right).
\end{multline}
Since $1 < b < q^{-1}$, $c > 0$, and $b < \displaystyle\frac{1+cq}{c+q^{n-1}}$,
the factors $1-bq^{n-2}$, $c+q^{n-2}$, and $1-bq^{n-1}+cq-bc = (1+cq)-b(c+q^{n-1})$ are all strictly positive,
so the coefficient on the left-hand side of \eqref{s4t5e1} is strictly positive.
Furthermore, Theorem~\ref{s2t3} gives $\widetilde{M}_{n-1}(z_{i,n}^{(2)};b,c;q) \widetilde{M}_{n-1}(z_{i+1,n}^{(2)};b,c;q)<0$ for $i=1,\ldots,n-1$.
By Theorem \ref{s4t3}, $z_{n,n}^{(2)} > z_{n-1,n}^{(2)} > \dots > z_{3,n}^{(2)} > q^{-2} > b/q > b$,
which ensures that $(z_{i,n}^{(2)}-b) > 0$ and $(z_{i,n}^{(2)}-b/q) > 0$ for each $i \in \{3,\dots,n-1\}$.
Hence we deduce from \eqref{s4t5e1} that for each $i \in \{3,\dots,n-1\}$,
$$ \widetilde{M}_{n-1}(z_{i,n}^{(2)};b/q^2,cq^2;q) \widetilde{M}_{n-1}(z_{i+1,n}^{(2)};b/q^2,cq^2;q)<0.$$
Thus, there is at least one zero of $\widetilde{M}_{n-1}(z;b/q^2,cq^2;q)$ in each interval $(z_{i,n}^{(2)},z_{i+1,n}^{(2)})$ for $i=3,\ldots,n-1$.
Since $z_{3,n-1}^{(2)}>q^{-2}$ for $n\ge4$, these zeros, together with the first two zeros in \eqref{s4t5e0}, account for all $n-1$ zeros of this polynomial.
Consequently, each of these intervals contains exactly one zero, and
\begin{multline}\label{s4t5e3}
1<z_{1,n-1}^{(2)}<b<z_{2,n-1}^{(2)}<q^{-1}<b/q<q^{-2}<z_{3,n}^{(2)}<z_{3,n-1}^{(2)}
<\cdots<z_{n-1,n-1}^{(2)}<z_{n,n}^{(2)}.
\end{multline}
For $n=3$, the terms involving $z_{3,n-1}^{(2)},\ldots,z_{n-1,n-1}^{(2)}$ are absent.

Evaluating the signs of the factors on the right hand side of \eqref{s4t5e1} for $i=1,2$, we obtain
\begin{equation*}
\widetilde{M}_{n-1}(z_{1,n}^{(2)};b/q^2,cq^2;q) \widetilde{M}_{n-1}(z_{2,n}^{(2)};b/q^2,cq^2;q)>0,
\end{equation*}
and
\begin{equation*}
\widetilde{M}_{n-1}(z_{2,n}^{(2)};b/q^2,cq^2;q) \widetilde{M}_{n-1}(z_{3,n}^{(2)};b/q^2,cq^2;q)>0.
\end{equation*}
Since the zeros are real and simple, the polynomial
$\widetilde{M}_{n-1}(z;b/q^2,cq^2;q)$ has an even number of zeros in each of $\left(z_{1,n}^{(2)},z_{2,n}^{(2)}\right)$ and $\left(z_{2,n}^{(2)},z_{3,n}^{(2)}\right)$.
By \eqref{s4t5e3}, the only possible zero of $\widetilde{M}_{n-1}(z;b/q^2,cq^2;q)$ in $\left(z_{2,n}^{(2)},z_{3,n}^{(2)}\right)$ is $z_{2,n-1}^{(2)}$.
Since the number of zeros in this interval is even, it follows that $z_{2,n-1}^{(2)}<z_{2,n}^{(2)}$.
Consequently, $z_{2,n-1}^{(2)}$ lies in $\left(z_{1,n}^{(2)},z_{2,n}^{(2)}\right)$.
The even zero count in this interval then forces $z_{1,n-1}^{(2)}$ to lie there as well.
Hence
\begin{equation*}
z_{1,n}^{(2)}<z_{1,n-1}^{(2)}<b<z_{2,n-1}^{(2)}<z_{2,n}^{(2)}.
\end{equation*}
Combining this with \eqref{s4t5e3} proves the asserted interlacing.
\end{proof}

\begin{remark}\label{rem2}
The case $n=3$ in Theorem~\ref{s4t5} involves a quadratic polynomial.
For $n\geq 4$, both polynomials are quasi-orthogonal of exact order $2$.
For $n=1$ and $n=2$, the zeros of $\widetilde{M}_{1}\left(z;b/q^2,cq^2;q\right)$ and $\widetilde{M}_{2}\left(z;b/q^2,cq^2;q\right)$
can be determined directly from \eqref{s1e3}:
\begin{enumerate}
\item[(i)] For $n=1$, the linear polynomial $\widetilde{M}_{1}\left(z;b/q^2,cq^2;q\right) = z - 1 + c(b-q)$ has the single real zero
\begin{equation*}
  z_{1,1}^{(2)} = 1 - c(b-q).
\end{equation*}
Whenever $0<q<1$, $c>0$, and $q<b<q^{-1}$ (in particular, for $1<b<q^{-1}$), we have $c(b-q)>0$ and hence $z_{1,1}^{(2)} < 1$.
Moreover, $z_{1,1}^{(2)} > 0$ if $c(b-q)<1$, $z_{1,1}^{(2)} = 0$ if $c(b-q)=1$, and $z_{1,1}^{(2)} < 0$ if $c(b-q)>1$.

\item[(ii)] For $n=2$, the zeros of the quadratic polynomial
\begin{equation*}
  \widetilde{M}_{2}\left(z;b/q^2,cq^2;q\right) = z^2 - \frac{(1+q) (1-c(b-1))}{q} z + \frac{1+c^2(b-1) (b-q)-c(b-1) (1+q)}{q}
\end{equation*}
are
\begin{equation*}
  z_{1,2}^{(2)}, z_{2,2}^{(2)} = \frac{(1+q) (1-c(b-1)) \mp \sqrt{(1-q) (1-q-c(b-1) (2-c(b-1)+q (2+c(b+3))))}}{2 q},
\end{equation*}
where the minus and plus signs correspond to $z_{1,2}^{(2)}$ and $z_{2,2}^{(2)}$, respectively.
Evaluating at $z=1$, $z=b$, and $z=q^{-1}$ gives
\begin{align*}
  \widetilde{M}_{2}\left(1;b/q^2,cq^2;q\right) &= \frac{c^2(b-q)(b-1)}{q}, \\
  \widetilde{M}_{2}\left(b;b/q^2,cq^2;q\right) &= \frac{(b-1)(c+1)\left(b(c+q)-(1+cq)\right)}{q}, \\
  \widetilde{M}_{2}\left(q^{-1};b/q^2,cq^2;q\right) &= \frac{c(b-1)\left(1-q^2+cq(b-q)\right)}{q^2}.
\end{align*}
In particular,
\begin{itemize}
\item if $q<b<1$, then $\widetilde{M}_{2}\left(1;b/q^2,cq^2;q\right) < 0$, so both zeros are real and satisfy $z_{1,2}^{(2)} < 1 < z_{2,2}^{(2)}$;
\item if $b=1$, then $\widetilde{M}_{2}\left(z;q^{-2},cq^2;q\right) = (z-1)(z-q^{-1})$, so $z_{1,2}^{(2)} = 1$ and $z_{2,2}^{(2)} = q^{-1}$;
\item if $1<b<\displaystyle\frac{1+cq}{c+q}$, then
\begin{equation*}
\widetilde{M}_{2}\left(1;b/q^2,cq^2;q\right)>0,\ \widetilde{M}_{2}\left(b;b/q^2,cq^2;q\right)<0,\text{ and } \widetilde{M}_{2}\left(q^{-1};b/q^2,cq^2;q\right)>0,
\end{equation*}
    so both zeros are real, simple, and satisfy
\begin{equation*}
  1 < z_{1,2}^{(2)} < b < z_{2,2}^{(2)} < q^{-1} < b/q.
\end{equation*}
In this case, since $z_{1,1}^{(2)} < 1$, the zeros of $\widetilde{M}_{2}\left(z;b/q^2,cq^2;q\right)$ and $(z-b)(z-b/q)\widetilde{M}_{1}\left(z;b/q^2,cq^2;q\right)$ interlace as
\begin{equation*}
  z_{1,1}^{(2)} < 1 < z_{1,2}^{(2)} < b < z_{2,2}^{(2)} < b/q.
\end{equation*}
\end{itemize}
\end{enumerate}
\end{remark}

\section{Numerical examples}\label{Sec3}
Unless otherwise stated, we take $(q,b,c)=\left(\tfrac12,\ \tfrac54,\ \tfrac14\right)$ and consider $n=2, 3, 4, 5, 6$ throughout this section.
For each $n\in\{3,4,5,6\}$, the following inequalities hold:
\begin{equation*}
0<q<1,\quad 0<bq=\tfrac58<1,\quad 1<b=1.25<q^{-1}=2,\quad b<\frac{1+cq}{c+q^{n-2}}<\frac{1+cq}{c+q^{n-1}}.
\end{equation*}
Thus, the hypotheses of Theorems~\ref{s2t3}, \ref{s2t4}, \ref{s4t3}, \ref{s4t4}, and~\ref{s4t5} are satisfied for $n=3, 4, 5, 6$.
The case $n=2$ is considered separately below.
All numerical approximations below were computed using the recurrence relation \eqref{s1e3} with 20-digit working precision and rounded to four decimal places.
Other numerical quantities were evaluated from their defining expressions.

\subsection*{The base case ($n=2$)}
For the orthogonal polynomial $\widetilde{M}_1(z;b,c;q)$, \eqref{s1e3} gives
\begin{equation*}
\widetilde{M}_1(z;b,c;q)=z-\frac{19}{16},\qquad x_{1,1}=\frac{19}{16}=1.1875,
\end{equation*}
whereas the quadratic polynomial
\begin{equation*}
\widetilde{M}_2(z;b/q^2,cq^2;q) = z^2-\frac{45}{16}\,z+\frac{235}{128}
\end{equation*}
has the zeros
\begin{equation*}
z_{1,2}^{(2)}=\frac{45-\sqrt{145}}{32}\approx 1.0300,\qquad z_{2,2}^{(2)}=\frac{45+\sqrt{145}}{32}\approx 1.7825.
\end{equation*}
Hence
\begin{equation*}
1<z_{1,2}^{(2)}<x_{1,1}<z_{2,2}^{(2)}<q^{-1}=2,
\end{equation*}
and in particular
\begin{equation*}
1<z_{1,2}^{(2)}<b=1.25<z_{2,2}^{(2)}<q^{-1}=2,
\end{equation*}
which illustrates the quadratic ordering used in the proof of Theorem~\ref{s4t5} for $n=3$.
The values of $\widetilde{M}_2\left(z;b/q^2,cq^2;q\right)$ at the five points $1,b,q^{-1},b/q,q^{-2}$ are
$\tfrac{3}{128}, -\tfrac{15}{128}, \tfrac{27}{128}, \tfrac{135}{128}, \tfrac{843}{128}$, respectively.
This matches the sign chain used in Theorem~\ref{s4t3}.

\subsection*{Theorems~\ref{s2t3}, \ref{s2t4}, \ref{s4t3}}
For $n=3,4,5,6$, the zeros are listed in Table~\ref{table:thm234}:

\begin{table}[ht]
\centering
\captionsetup{skip=5pt}
\caption{Zeros of $\widetilde{M}_n(z;b/q^2,cq^2;q)$ and $\widetilde{M}_{n-1}(z;b,c;q)$ for $n=3,4,5,6$} \label{table:thm234}
\small
\resizebox{\textwidth}{!}{
\begin{tabular}{c|c|c}
$n$ & zeros of $\widetilde{M}_n(z;b/q^2,cq^2;q)$                      & zeros of $\widetilde{M}_{n-1}(z;b,c;q)$ \\\hline
$3$ &        $\{1.0043,\ 1.9457,\ 5.3625\}$                           & $\{1.0866,\ 3.9759\}$ \\
$4$ &   $\{1.0016,\ 1.9747,\ 4.6895,\ 17.6467\}$                      & $\{1.0577,\ 3.2287,\ 14.5261\}$ \\
$5$ & $\{1.0010,\ 1.9835,\ 4.4808,\ 14.1446,\ 61.7027\}$              & $\{1.0465,\ 2.9806,\ 11.3316,\ 54.9538\}$ \\
$6$ & $\{1.0007,\ 1.9870,\ 4.3964,\ 12.9607,\ 48.0344,\ 226.9333\}$   & $\{1.0415,\ 2.8760,\ 10.2500,\ 42.3657,\ 212.7793\}$
\end{tabular}
}
\end{table}
\noindent In each row, the two sets of zeros interlace as asserted in Theorem~\ref{s2t3}.
Since $b=5/4>1$, Theorem~\ref{s2t4} predicts $z_{1,n}^{(2)}>1$ in the present setting; this is confirmed by the table.
The zeros also satisfy
\begin{equation*}
1<z_{1,n}^{(2)}<b<z_{2,n}^{(2)}<q^{-1}<b/q<q^{-2}<z_{3,n}^{(2)}
\end{equation*}
for $n=3,4,5,6$, in agreement with Theorem~\ref{s4t3}.

\subsection*{Theorem~\ref{s4t4} (equal-degree comparison)}
\begin{table}[ht]
\centering
\captionsetup{skip=5pt}
\caption{Zeros of $\widetilde{M}_n(z;b/q^2,cq^2;q)$ and $\widetilde{M}_{n}(z;b,c;q)$ for $n=3,4,5,6$} \label{table:thm5-1}
\small
\resizebox{\textwidth}{!}{
\begin{tabular}{c|c|c}
$n$ & zeros of $\widetilde{M}_n(z;b/q^2,cq^2;q)$                      & zeros of $\widetilde{M}_{n}(z;b,c;q)$ \\\hline
$3$ &        $\{1.0043,\ 1.9457,\ 5.3625\}$                           & $\{1.0577,\ 3.2287,\ 14.5261\}$ \\
$4$ &   $\{1.0016,\ 1.9747,\ 4.6895,\ 17.6467\}$                      & $\{1.0465,\ 2.9806,\ 11.3316,\ 54.9538\}$ \\
$5$ & $\{1.0010,\ 1.9835,\ 4.4808,\ 14.1446,\ 61.7027\}$              & $\{1.0415,\ 2.8760,\ 10.2500,\ 42.3657,\ 212.7793\}$ \\
$6$ & $\{1.0007,\ 1.9870,\ 4.3964,\ 12.9607,\ 48.0344,\ 226.9333\}$   & $\{1.0392,\ 2.8277,\ 9.7891,\ 38.1012,\ 163.4517,\ 836.1036\}$
\end{tabular}
}
\end{table}
\noindent For $q=\tfrac{1}{2}$, $c=\tfrac{1}{4}$,
\begin{equation*}
b=1.25 < \frac{1+cq+q^n}{c+q^{n-1}+q^n} \qquad (n=3,4,5,6),
\end{equation*}
so case~(i) of Theorem~\ref{s4t4} applies. Table~\ref{table:thm5-1} confirms the alternating ordering
\begin{equation*}
1<z_{1,n}^{(2)}<x_{1,n}<z_{2,n}^{(2)}<q^{-1}<x_{2,n}<z_{3,n}^{(2)}<\cdots<z_{n,n}^{(2)}<x_{n,n}
\end{equation*}
in every row.
Case~(ii) of Theorem~\ref{s4t4} is not tested here, because for the chosen parameters,
\begin{equation*}
\frac{1+cq+q^n}{c+q^{n-1}+q^n}\ge q^{-1}
\end{equation*}
for $n=3,4,5,6$.
To illustrate case~(ii) of Theorem~\ref{s4t4} numerically we take $n=5$, $q=\tfrac12$ and $c=1$.
Combining the conditions in case~(ii) with the standing assumptions of Theorem~\ref{s4t4}  gives $7/5<b<24/17$.
Choosing $b=1.405$, $b=1.40729$, and $b=1.41$ illustrates the two strict subcases and a numerical example close to the transition between them.

\begin{table}[ht]
\centering
\captionsetup{skip=5pt}
\caption{Zeros of $\widetilde{M}_5(z;b/q^2,cq^2;q)$ and $\widetilde{M}_{5}(z;b,c;q)$} \label{table:thm5-2}
\small
\resizebox{\textwidth}{!}{
\begin{tabular}{c|c|c|c}
$b$      & $E_5^q(b,c)$  & zeros of $\widetilde{M}_5(z;b/q^2,cq^2;q)$                 & zeros of $\widetilde{M}_5(z;b,c;q)$ \\\hline
$1.405$  & $1.1750$      & $\{1.2502,\, 1.4305,\, 6.5966,\, 34.1938,\, 191.9739\}$    & $\{1.2562,\, 6.2869,\, 30.6842,\, 146.9887,\, 794.2290\}$ \\
$1.40729$ & $1.2552$      & $\{1.2551,\, 1.4245,\, 6.5884,\, 34.1763,\, 191.9297\}$   & $\{1.2551,\, 6.2835,\, 30.6768,\, 146.9721,\, 794.1866\}$ \\
$1.41$   & $1.3500$      & $\{1.2613,\, 1.4170,\, 6.5786,\, 34.1556,\, 191.8775\}$    & $\{1.2538,\, 6.2794,\, 30.6679,\, 146.9524,\, 794.1364\}$
\end{tabular}
}
\end{table}
\noindent In each row of Table~\ref{table:thm5-2}, the $n-2=3$ zeros $z_{3,5}^{(2)},z_{4,5}^{(2)},z_{5,5}^{(2)}$ and
the $n-1=4$ zeros $x_{2,5},x_{3,5},x_{4,5},x_{5,5}$ interlace on $(q^{-1},\infty)=(2,\infty)$ according to
\begin{equation*}
2=q^{-1}<x_{2,5}<z_{3,5}^{(2)}<x_{3,5}<z_{4,5}^{(2)}<x_{4,5}<z_{5,5}^{(2)}<x_{5,5}.
\end{equation*}
On the interval $(1,2)$, for $b=1.405$, the zeros satisfy
$1<z_{1,5}^{(2)}<x_{1,5}<z_{2,5}^{(2)}<2$, corresponding to \(E_5^q(b,c)<x_{1,5}\).
For $b=1.40729$, the two smallest zeros both round to $1.2551$, although they are distinct.
Since $E_5^q=1.25515>x_{1,5}$, this example lies close to the transition, on the side where $x_{1,5}<z^{(2)}_{1,5}$.
Finally, for $b=1.41$, the zeros satisfy $1<x_{1,5}<z_{1,5}^{(2)}<z_{2,5}^{(2)}<2$, corresponding to $E_5^q(b,c)>x_{1,5}$.
\subsection*{Theorem~\ref{s4t5} (interlacing with the zeros of $(z-b)$ and $(z-b/q)$)}
For $(q,b,c)=\left(\tfrac12,\ \tfrac54,\ \tfrac14\right)$ and $n=3,4,5,6$, we have
$1<b=\tfrac54<q^{-1}=2$ and
\begin{equation*}
b=\frac{5}{4} < \frac{1+cq}{c+q^{n-2}} \in \left\{\frac{3}{2},\ \frac{9}{4},\ 3,\ \frac{18}{5}\right\},
\end{equation*}
so Theorem~\ref{s4t5} applies.
Using the zeros of $\widetilde{M}_n(z;b/q^2,cq^2;q)$ from
Table~\ref{table:thm234} together with the zeros $\{1.0300,\ 1.7825\}$ of
$\widetilde{M}_2(z;b/q^2,cq^2;q)$ and the nodes $b=1.25$ and $b/q=2.5$, we see that
\begin{equation*}
1 < z_{1,n}^{(2)} < z_{1,n-1}^{(2)} < b < z_{2,n-1}^{(2)} < z_{2,n}^{(2)} < b/q < z_{3,n}^{(2)} < z_{3,n-1}^{(2)} < \cdots < z_{n,n}^{(2)}
\end{equation*}
holds strictly for the cases when $n=4,5,6$.
For $n=3$, the ordering is
\begin{equation*}
1 < z_{1,3}^{(2)} < z_{1,2}^{(2)} < b < z_{2,2}^{(2)} < z_{2,3}^{(2)} < b/q < z_{3,3}^{(2)}.
\end{equation*}

\section*{Acknowledgements}
The research of K. Jordaan was partially funded by DSTI-NRF Centre of Excellence in Mathematical and Statistical Sciences (CoE-MaSS), South Africa.
Opinions expressed and conclusions arrived at in this paper are those of the authors and are not necessarily to be attributed to the CoE-MaSS.

\bibliography{PKKJ2}

\end{document}